\documentclass{amsart}

\usepackage{amssymb}
\usepackage{graphicx} 

\usepackage{pifont}
\usepackage{mathrsfs}
\usepackage{stmaryrd}
\usepackage{amsfonts}
\usepackage{MnSymbol}
\usepackage{url}

\usepackage{bbm}
\usepackage{bussproofs}
\usepackage{array,booktabs}
\usepackage{multirow}

\usepackage{amsfonts}
\usepackage{amsmath}
\usepackage{amsthm}
\usepackage{natbib}
\usepackage{tikz,subfigure}

\usepackage{mathdots}
\newtheorem{theorem}{Theorem}

\usepackage{stmaryrd,graphicx}

\newcommand{\IMPL}{\rightarrow}

\newcommand{\AND}{\wedge}

\newcommand{\OR}{\vee}
\newcommand{\EQ}{\leftrightarrow}
\newcommand{\NOT}{\neg}

\newtheorem{proposition}{Proposition}

\newcommand{\IOR}{\mathbin{\mbox{{\footnotesize \text{\rotatebox[origin=c]{-90}{$\geqslant$}}}}}}
\newcommand{\IEX}{\mathord{\exists\hspace{-.4em}\exists}}

\title[Towards Type-Theoretic Inquisitive Logic]{Towards Type-Theoretic Inquisitive Logic: \\ A Common Semantic Framework  for \\ Classical and Constructive Reasoning}
\author{Vít Punčochář}
\address[]{%
  \hspace*{-\parindent}Vít Punčochář\newline
Charles University, Faculty of Arts\newline
  nám. Jana Palacha 1/2\newline
  116 38 Praha 1\newline
  Czech Republic\newline
  Email: vit.puncochar@ff.cuni.cz
}

\thanks{
The author has been supported by GA{\v C}R grant ``The role of set theory in modern mathematics'' (24-12141S). I am grateful to Ivano Ciardelli, Ivo Pezlar and Ansten Klev for fruitful discussions that helped me shape this paper.}

\begin{document}

\begin{abstract}
\noindent The opposition between classical and constructive reasoning is reflected in two major foundational paradigms: classical set-theoretic foundations and constructive type-theoretic foundations. This paper revisits this opposition from the perspective of Kolmogorov’s proposal to understand classical logic as a calculus of propositions and intuitionistic logic as a calculus of problems. We argue that inquisitive logic can be understood as a contemporary realization of this view: it combines a classical logic of statements with a constructive logic of questions that express problems grounded in propositional content. On this basis, we develop a type-theoretic semantics for higher-order inquisitive logic, and show how the standard support-conditional semantics of inquisitive logic can be recovered from the proposed type-theoretic semantics. As an application, we establish a higher-order normal-form result analogous to the disjunctive normal-form theorem of propositional inquisitive logic, which has no direct counterpart in the standard first-order setting. The framework thus provides a first step towards a type-theoretic treatment of inquisitive logic in which classical propositions and constructive questions can be represented within a common setting.
\end{abstract}

\maketitle


\section{Introduction}

One of the most fundamental distinctions in modern logic is that between classical and constructive reasoning. The modern formal framework for classical reasoning took shape in the nineteenth century, especially through the work of \cite{boole47, boole54} and \cite{frege79}. Classical reasoning is closely associated with the set-theoretic approach to the foundations of mathematics. In the early twentieth century, Brouwer challenged this approach through a radical philosophy of mathematics that rejected the unrestricted application of certain principles of classical logic, most notably the principle of excluded middle. He developed a program for intuitionistic foundations that sought to replace classical set theory and classical mathematical reasoning with a constructive approach \citep[see][]{brouwer75}.

Brouwer’s ambitions were not realized: intuitionistic mathematics, though extensively developed, did not displace classical mathematics, which continues to employ principles that are invalid intuitionistically. Nevertheless, the intuitionistic program has been remarkably fruitful. In 1930, Arend Heyting formalized intuitionistic reasoning in a system of intuitionistic logic. The Curry–Howard correspondence later revealed deep connections between intuitionistic logic and computation \citep{curry34, howard80}. In the 1970s, Per Martin-Löf developed constructive type theory, which provided a theoretical foundation for the subsequent development of homotopy type theory and the univalent foundations of mathematics \citep{lof84, hott13}.

How can the continued dominance of classical reasoning be reconciled with the fruitfulness of constructive methods? As early as 1932, Andrei Kolmogorov suggested that the conflict between classical and intuitionistic logic dissolves once they are understood as governing different domains: classical logic is a \emph{calculus of propositions}, whereas intuitionistic logic is a \emph{calculus of problems} \citep{kolmogorov32}.\footnote{For a detailed discussion of Kolmogorov’s interpretation of intuitionistic logic, see \cite{rodin25}.}

Like propositions, mathematical problems have logical structure and stand in logical relations. For example, \emph{determining the greatest common divisor of any two natural numbers} is a general problem, while \emph{determining the greatest common divisor of 24 and 60} is one of its particular instances. The logical relation between a general problem and its particular instances parallels that between a general statement (\emph{every even integer greater than two is the sum of two prime numbers}) and its instances (\emph{56 is the sum of two prime numbers}). However, not all laws governing propositions carry over to problems. This is uncontroversial even from a classical perspective: one need not accept Brouwer's radical views to recognize a logic of problems whose laws differ in some respects from those of classical logic.

Despite their clear distinction, propositions and problems interact. For example, the problem of proving or disproving the Goldbach conjecture concerns two propositions (the conjecture and its negation) and requires establishing which of them holds. The problem of finding a counterexample to the conjecture requires finding an object for which a certain proposition holds. The grammar of propositions must therefore be integrated with the grammar of problems.

Kolmogorov's own examples already exhibit such interactions, but he addressed the issue explicitly only in a 1985 commentary. There he wrote that the 1932 paper ``was written with the hope that the logic of solutions of problems would later become a regular part of courses on logic. It was intended to construct a unified logical apparatus dealing with objects of two types---propositions and problems'' \citep[][p.~452]{kolmogorov91}. We call the project of constructing such an apparatus \emph{Kolmogorov's program}. Realizing this program would obviously be of great significance because it would broaden the traditional conception of logic as the study of logical relations among propositions and bring two fundamental aspects of rationality---reasoning and problem solving---within a single foundational framework. Kolmogorov himself, however, did not construct such an apparatus.

Despite widespread recognition of Kolmogorov’s importance in the history of intuitionistic logic, his program has rarely been pursued as a research project in its own right. There are, however, significant exceptions. His student Yuri Medvedev sought to formalize Kolmogorov’s interpretation of intuitionistic logic \citep{medvedev62, medvedev66}. Arguing that infinite problems can be approximated by finite ones, he restricted his attention to ``finite problems'' and developed a precise semantics for them. However, this semantics was restricted only to the language of propositional logic and it did not explicitly address the interaction of problems with propositions. Interestingly, the logic determined by Medvedev's semantics, known as Medvedev logic, is strictly stronger than intuitionistic propositional logic. Whether Medvedev logic is decidable remained a longstanding open question until 2026, when AI-assisted research established its undecidability \citep{pawlowski26, almeidaknudstorp26}.

Per Martin-Löf explicitly notes that types in his intuitionistic type theory can be interpreted as problems in Kolmogorov’s sense. However, he also interprets types as propositions, which is an identification that is central to his development of the propositions-as-types paradigm. He thus denies any essential distinction between propositions and problems within his constructive framework \citep{lof84}. This position runs directly counter to the spirit of Kolmogorov’s program.

Homotopy type theory, which builds on Martin-Löf’s intuitionistic type theory, singles out a special class of types called \emph{mere propositions}, in which any two inhabitants are equal. Excluded middle can consistently be postulated for mere propositions, yielding a classical propositional layer within an otherwise constructive framework \citep[][Chapter 3]{hott13}. The distinction between mere propositions and types in general can therefore be viewed through the lens of Kolmogorov’s program, although this connection seems rarely to be made explicit (\cite{rodin25} being an exception).

In contrast to Martin-Löf’s identification of propositions and problems, \cite{melikhov13, melikhov15} developed a logical framework that closely follows Kolmogorov’s program. His joint logic of problems and propositions, QHC, treats classical logic as the logic of propositions and intuitionistic logic as the logic of problems, and adds operators connecting the two. One of these operators transforms a problem $P$ into the proposition expressing that $P$ has a solution; the other operator transforms any proposition $A$ into the problem of proving $A$. Melikhov’s work seems to us the most faithful attempt to realize the program envisaged by Kolmogorov.

Our approach in this paper is somewhat different. We begin by observing that a framework with an architecture strikingly similar to that called for by Kolmogorov's program has emerged in recent decades from an entirely different tradition. Inquisitive logic, developed within formal semantics, is a logic of questions grounded in a logic of statements \citep{ciardellietall18, ciardelli23}. It treats statements classically and uses operators with distinctly constructive behaviour to form questions from them.\footnote{Here and below, \emph{constructive} is not used as synonymous with \emph{intuitionistic}. Rather, it refers to the solution-sensitive character of the inquisitive operators: inquisitive disjunction and the inquisitive existential quantifier require, respectively, the selection of a disjunct and the specification of a witness, which is reflected in the corresponding disjunction and existence properties.} For example, inquisitive disjunction combines the statements \emph{that María is at home} and \emph{that María is in the library} into the question \emph{whether María is at home or in the library}. Since questions arise only through such operators, there are no atomic questions. In this sense, inquisitive logic treats questions as grounded in statements.

That this architecture emerged independently of Kolmogorov’s work, from linguistic rather than mathematical motivations, is significant. Two traditions with very different origins (the foundations of mathematics and natural-language semantics) have converged on the same two-sorted picture. Viewed through the lens of Kolmogorov’s program, questions express problems constructed from propositions. Inquisitive logic can thus be understood as a particularly attractive independent route to realizing the program.

However, connecting inquisitive logic with Kolmogorov’s program requires overcoming a serious obstacle. In its usual presentation, inquisitive logic focuses on empirical rather than mathematical questions. Its canonical semantics is motivated by the idea of information exchange: a questioner lacks certain information and seeks to reach an informationally richer state in which the question is resolved. In mathematical inquiry, by contrast, the difficulty often lies in deriving an answer from premises and definitions already available to the questioner. The questions ``Who is invited to Ann’s wedding?'' and ``What are the prime factors of 60?'' both ask which objects have a certain property. The first typically arises from a gap in information, whereas the second arises from a gap in reasoning. Inquisitive semantics provides a nontrivial analysis of the former but is less naturally suited to the latter. Its standard semantics therefore does not by itself adequately capture the mathematical problem solving that originally motivated Kolmogorov’s program.

We believe that this limitation can be overcome by reformulating inquisitive semantics within a richer type-theoretic framework. Some type-theoretic features of inquisitive semantics and logic have already been identified. Ciardelli’s (2018) account of questions as information types shows that logical operations on questions correspond systematically to familiar operations on types. For example, conjunction applied to two questions (e.g. \emph{Who wrote the book and when was it published?}) is naturally related to forming a product type: an answer to the compound question is a pair of answers to its component questions. The implication operation on questions is systematically related to functional dependencies between them. For example, the question \emph{whether María passed the test} can depend on the question \emph{how many points María received in the test} in many different ways, according to a rule specifying the pass threshold. The type of such dependencies between questions corresponds to the type of functions in type theory, generated by the function-space operation \citep{ciardelli18, puncocharnoguera26}.

Despite these indications, the connection between inquisitive logic and type theory has not yet been satisfactorily articulated. In this paper, we take some first steps towards articulating this connection by developing a type-theoretic semantics for higher-order inquisitive logic. The framework represents questions by structured types of possible resolutions while retaining a classical treatment of declarative content. This provides a setting in which the relation between inquisitive and type-theoretic ideas can be investigated directly and in which the scope of inquisitive semantics can be extended beyond its standard first-order formulation.

More specifically, the resulting framework clarifies how the distinction between standard model-theoretic semantics and resolution-based inquisitive semantics \citep{ciardellietall18, ciardelli23} corresponds to two fundamentally different paradigms in type theory. Standard model-theoretic semantics for predicate logic can be viewed as a fragment of Church’s simple theory of types \citep{church40}, in which logical formulas are represented as terms. By contrast, resolution-based inquisitive semantics is more naturally aligned with intuitionistic type theory \citep{lof84}, in which formulas correspond to types. Our framework thus sheds some light on the relationship between inquisitive logic and intuitionistic type theory. In particular, it clarifies the conceptual connection between Ciardelli’s conception of questions as information types \citep{ciardelli18} and key type-theoretic ideas such as the propositions-as-types paradigm.\footnote{Type-theoretic approaches to inquisitive semantics have also been developed in the tradition of Montague semantics \citep{ciardellietal17, degrooterichard21}. These approaches employ a simply typed lambda calculus in which formulas and their semantic interpretations are represented at the level of terms. In this respect, they belong to the formulas-as-terms tradition rather than to the formulas-as-types approach explored here.}

Our approach is deliberately hybrid. While it draws on a range of type-theoretic ideas, the semantics itself is developed within a set-theoretic framework, using a standard foundational theory such as ZFC as the metatheory. This approach is well suited to inquisitive logic, which combines the non-constructive classical logic of statements with a constructive layer of questions. It is also very much in the spirit of Kolmogorov's view that constructive and non-constructive methods can and should be reconciled.

\section{Formulas as $a$-terms}
\label{s:propasterms}

The difference between the two type-theoretic traditions, one connected to the \emph{formulas-as-terms} approach and the other to the \emph{formulas-as-types} approach, will be reflected in a distinction between two hierarchies of types. The first will be called the \emph{$a$-hierarchy} and the second the \emph{$b$-hierarchy}. The $a$-hierarchy corresponds to Church's simple theory of types \citep{church40}. The $b$-hierarchy is more closely related to intuitionistic type theory.

The definition of $b$-types is dependent on the definition of $a$-types so we have to introduce $a$-types first. Let us start with the definition of the \emph{$a$-type symbols}:
\begin{itemize}
    \item[(a)] there are two primitive $a$-type symbols: $\mathbb{D}$ and $\mathbb{B}$;
    \item[(b)] if $A, B$ are $a$-type symbols then $A\IMPL B$ is an $a$-type symbol;
    \item[(c)] nothing else is an $a$-type symbol.
\end{itemize}
The symbol $\mathbb{D}$ will represent an arbitrary domain of discourse; the symbol $\mathbb{B}$ will represent the type of the Boolean truth values; for any $a$-type symbols $A, B$, the symbol $A \to B$ will represent the type of all functions from the type associated with the symbol $A$ to the type associated with the symbol $B$. This will be made precise later in the definition of a model. For now, just a system of symbols has been introduced.

In the next step we introduce the language of \emph{$a$-terms}. Every $a$-term will be associated with a single $a$-type symbol. We write $t:A$ if $t$ is an $a$-term of the $a$-type $A$. We can assume that there is infinitely but countably many variables and constants of each $a$-type. We call these symbols respectively $a$-variables and $a$-constants. There are two ways of forming more complex $a$-terms from simpler ones, corresponding to the operations of function application and function formation:
\begin{itemize}
    \item[(a)] if $t: A \IMPL B$ and $s:A$ then $t(s):B$;
    \item[(b)] if $x:A$ is an $a$-variable and $t:B$ then $\lambda x. t:A \to B$.
\end{itemize}
If we want to indicate the type of $x$ in the term $\lambda x. t$ we write $\lambda x^A. t$. Functions with more than one argument are captured in terms of one argument functions in the usual way using the currying technique. For example, a two argument function in the domain $\mathbb{D}$ corresponds to a function of the type $\mathbb{D} \IMPL (\mathbb{D} \IMPL \mathbb{D})$. We will sometimes write  $[\mathbb{D}, \mathbb{D}] \to \mathbb{D}$ instead of $\mathbb{D} \IMPL (\mathbb{D} \IMPL \mathbb{D})$. As regards $a$-terms, if $t:[\mathbb{D}, \mathbb{D}] \to \mathbb{D}$, $s:\mathbb{D}$, $u:\mathbb{D}$, we might write $t(s,u)$ instead of $t(s)(u)$. We will use similar conventions for functions with more arguments.

The language of $a$-type symbols and $a$-terms can be interpreted in particular models. By a \emph{model} $M$ we understand a function that associates every $a$-type symbol $A$ with a particular set $M(A)$, and every constant $c:A$ with an arbitrary element $M(c) \in M(A)$. Instead of $M(A), M(c)$, we usually write respectively $A^M, c^M$. In every model $M$ we assume that $\mathbb{B}^M=\mathsf{Boole}$, where $\mathsf{Boole}$ is the set of two truth values $\{\mathsf{true}, \mathsf{false}\}$. $\mathbb{D}^M$ can be an arbitrary nonempty set. Moreover, for any $a$-type symbols $A, B$, we assume that $(A \to B)^M$ is the set $A^M \to B^M$ of all functions from $A^M$ to $B^M$.\footnote{We use the symbol $\to$ in the notation for $a$-type symbols as well as in the notation for the operation forming sets of functions. Later we will use the same symbol also for implication. Some other symbols will also be used in multiple ways but the intended interpretation will always be clear from the context.} We will call the sets corresponding to $a$-type symbols simply \emph{$a$-types}. Note that the hierarchy of $a$-types is dependent on $M$. More precisely, the whole hierarchy is uniquely determined by specification of the set $\mathbb{D}^M$.

An \emph{assignment} $e$ in a model $M$ is a map mapping every variable $x:A$ to an element of $A^M$. If $x$ is a variable of type $A$ and $k \in A^M$  then $e[x \mapsto k]$ is the assignment mapping the variable $x$ to $k$ and every other variable $y$ to $e(y)$.

Let $M$ be a model and $e$ an assignment in $M$. Relative to $M, e$, we assign to every $a$-term $t:A$ an element $|t|^M_e \in A^M$, in accordance with the following clauses:
\begin{itemize}\setlength{\itemsep}{3pt}
    \item $|c|^M_e = c^M$, for every constant $c$;
    \item $|x|^M_e = e(x)$, for every variable $x$;
    \item $|t(s)|^M_e = |t|^M_e(|s|^M_e)$;
    \item $|\lambda x^A.t|^M_e(k) = |t|^M_{e[x\mapsto k]}$, for every $k \in A^M$.
\end{itemize}
This type-theoretic semantics expands the usual Tarskian semantics for the logic of first-, second-, and any other order. Let us consider, for an illustration, the language $\mathcal{L}^2$ of second-order logic with the following grammar:\footnote{The choice of primitive logical symbols is motivated by a later comparison with an inquisitive language. Other operators, like $\NOT, \OR, \EQ, \exists^i, \exists^p_n$ can be defined in the usual way.}
\[\vartheta, \tau ::= P(t_1, \ldots, t_n) \mid X(t_1, \ldots, t_n) \mid \mathsf{f} \mid \vartheta \supset \tau \mid \vartheta~\&~\tau \mid \forall^i x \vartheta \mid \forall^p_n X \vartheta \]
The quantifier $\forall^i$ binds individual variables. For any $n$ the quantifier $\forall^p_n$ binds $n$-ary predicate variables. The formula $\mathsf{f}$ is a constant for falsity.

Every expression of the language $\mathcal{L}^2$ can be viewed as a particular $a$-term of a certain $a$-type. In particular, every well-formed $\mathcal{L}^2$-formula is an $a$-term of the type $\mathbb{B}$. Every individual constant, as well as every individual variable, is of the type $\mathbb{D}$. Every function symbol with one argument is of the type $\mathbb{D} \to \mathbb{D}$, with two arguments of the type $[\mathbb{D} ,\mathbb{D}] \to \mathbb{D}$, and so on. Every unary predicate (or predicate variable) is of the type $\mathbb{D} \to \mathbb{B}$, every binary predicate of the type $[\mathbb{D}, \mathbb{D}] \to \mathbb{B}$, and so on. The connectives $\&, \supset$ are of the type $[\mathbb{B}, \mathbb{B}] \to \mathbb{B}$. So, for example, $P(x) \& R(f(x,y), z)$ is just a clearer presentation of the term $\&(P(x))(R(f(x)(y))(z))$. One can calculate the types and see that the whole expression is indeed of the type $\mathbb{B}$. 

The quantifier $\forall^i$ is of the type $(\mathbb{D} \to \mathbb{B}) \to \mathbb{B}$. As such, it can be viewed as a second-order predicate. The quantifier $\forall^p_1$ is of the type $((\mathbb{D} \to \mathbb{B}) \to \mathbb{B}) \to \mathbb{B}$, hence corresponding to a third-order predicate. $\forall^p_2$ is of the type $(([\mathbb{D},\mathbb{D}] \to \mathbb{B}) \to \mathbb{B}) \to \mathbb{B}$, and so on. The formulas $\forall^ix\vartheta$, $\forall^p_n X \vartheta$, when viewed as $a$-terms are respectively abbreviations for $\forall^i (\lambda x.\vartheta)$ and $\forall^p_n (\lambda X.\vartheta)$.

Let us fix a model $M$ and an assignment $e$ in $M$. The value of the non-logical constants is given directly by $M,e$. The value of the logical symbols is fixed in the following uniform way. We always have $| \mathsf{f} |^M_e=\mathsf{false}$. The connectives $\supset, \&$ are interpreted by the usual truth-functions and the interpretations of the quantifiers are defined in the following way:
\begin{itemize}\setlength{\itemsep}{3pt}
\item $|\forall^i |^M_e(f)= \mathsf{true}$ iff $f(d)=\mathsf{true}$, for every $d \in \mathbb{D}^M$;
\item $|\forall^p_n |^M_e(g)= \mathsf{true}$ iff $g(k)=\mathsf{true}$, for every $k \in ([\underbrace{\mathbb{D}, \ldots, \mathbb{D}}_\text{$n$-times}] \to \mathbb{B})^M$.
\end{itemize}
One can see that this semantics directly corresponds to the standard semantics of second-order logic. In the same way, one can include quantification of all orders. 

\section{Formulas as $b$-types (of possible resolutions)}

Now we can move to the $b$-hierarchy of types. We first define an appropriate language for the $b$-hierarchy. In this language formulas are captured on the level of types. Accordingly, the \emph{$b$-type symbols} will also be called $\mathcal{L}_{inq}$-formulas because they can be viewed as formulas of a higher-order inquisitive logic. 

First, following Frege's characterization of concepts as specific functions (possibly with more than one argument) that assign truth values, we will call an $a$-term a \emph{concept symbol} if its type is of the shape $[A_1, \ldots, A_n] \to \mathbb{B}$. The $a$-terms of the type $\mathbb{B}$ can be viewed as function symbols with nullary arity and thus as a limiting case of concept symbols. For the moment, we work in an extensional setting; an intensional variant of the language will be introduced in Section \ref{s:infosup}.

For every concept symbol $s_0: [A_1, \ldots, A_n] \to \mathbb{B}$ and $a$-terms $s_1:A_1$, $\ldots$, $s_n:A_n$, the expression $s_0(s_1, \ldots, s_n)$ is an $a$-term of the type $\mathbb{B}$. Since we now move to the formulas-as-types paradigm, we want to lift such $a$-terms to the level of $b$-types. In doing that we need to distinguish clearly when the expression is regarded as an $a$-term and when it is regarded as a $b$-type symbol. For this purpose we will use the following notation. For any $a$-terms $s_0: [A_1, \ldots, A_n] \to \mathbb{B}$,  $s_1:A_1$, $\ldots$, $s_n:A_n$ we introduce a $b$-type symbol $T(s_0,s_1, \ldots, s_n)$. Such $b$-type symbols will play the role of elementary $\mathcal{L}_{inq}$-formulas. Given this definition of elementary $\mathcal{L}_{inq}$-formulas, all formulas of the language $\mathcal{L}_{inq}$ (i.e. all the $b$-type symbols) are generated by the following grammar:\footnote{We will write the variables attached to quantifiers as subscripts, since we also need to indicate their types, which can otherwise make expressions too long in some contexts.}
\[\varphi, \psi ::= T(s_0, s_1,\ldots, s_n) \mid \varphi \AND \psi \mid \varphi \IMPL \psi \mid \forall_{x:A}\varphi \mid \varphi \IOR \psi \mid \IEX_{x:A} \varphi\]

In the quantified $\mathcal{L}_{inq}$-formulas the symbol $A$ can be any $a$-type symbol and $x$ any $a$-variable of the type $A$. We can also introduce the following defined symbols: $\bot =_{def} T(\mathsf{f})$,\footnote{As in the previous section, $\mathsf{f}$ is an $a$-constant of the type $\mathbb{B}$ interpreted in every model by the value $\mathsf{false}$. So, $\mathsf{f}$ is a concept symbol with nullary arity and $T(\mathsf{f})$ is the corresponding $b$-type symbol.} $\NOT \varphi =_{def} \varphi \IMPL \bot$, $\alpha \OR \beta =_{def} \NOT (\NOT \alpha \AND \NOT \beta)$, $\varphi \EQ \psi =_{def} (\varphi \IMPL \psi) \AND (\psi \IMPL \varphi)$, $\exists_{x:A} \alpha =_{def} \NOT \forall_{x:A} \NOT \alpha$, $?\varphi =_{def} \varphi \IOR \NOT \varphi$, $! \varphi =_{def} \NOT \NOT \varphi$.

The $\{\IOR$, $\IEX\}$-free $\mathcal{L}_{inq}$-formulas will be called \emph{declarative}. We will systematically use $\alpha, \beta$ as metavariables for declarative $\mathcal{L}_{inq}$-formulas and $\varphi, \psi$ for arbitrary $\mathcal{L}_{inq}$-formulas.

As is common in inquisitive semantics, the symbols $\IOR, \IEX$ are interpreted as question-generating operators: $\alpha \IOR \beta$ is the question \emph{whether $\alpha$ or $\beta$}; $?\alpha$ is the yes/no question \emph{whether $\alpha$ (or not)}, $\IEX_{x:A} \alpha$ asks for some instance of an object $x$ of the type $A$ satisfying $\alpha$. But the inquisitive operators can also be embedded under other operators: $?\alpha \AND ?\beta$ is the conjunctive question \emph{whether $\alpha$ and whether $\beta$}; $\alpha \IMPL ?\beta$ is the conditional question \emph{whether $\beta$ if $\alpha$}; $\forall_{x:A} ?T(s,x)$ is the general question asking for a specification of the extension of the concept $s$ by deciding for every $x:A$ whether $x$ falls under $s$ or not. If $\varphi$ is a question, $!\varphi$ expresses the information presupposed by $\varphi$.

The semantics that we will introduce for $\mathcal{L}_{inq}$ is strongly inspired by the semantics of problems developed originally by \cite{medvedev62, medvedev66} in order to formalize Kolmogorov's interpretation of intuitionistic logic as a calculus of problems \citep{kolmogorov32}. A similar framework has been employed in the context of an epistemic analysis of propositional inquisitive logic in \cite{wangetal22}. We will construct a modified version of the framework, one that is adapted to the language $\mathcal{L}_{inq}$ of higher-order inquisitive logic.  Medvedev's semantics was formulated for a propositional language, though a particular version has also been developed for predicate logic in \cite{miglioli92}, in order to study a constructive notion of a database. At the propositional level, the connection between Medvedev's logic and inquisitive logic is well known \citep{miglioli89, ciardelliroelofsen11}.

Now we will assume that a model $M$ and an assignment $e$ in $M$ are fixed. Relative to $M$ the hierarchy of $b$-types is generated. We assume that there are singleton $b$-types $\mathcal{T}(\mathsf{true})=\{\mathsf{true}\}$ and $\mathcal{T}(\mathsf{false})=\{\mathsf{false}\}$.\footnote{If one wishes to ensure that these $b$-types are disjont with the $a$-type $\mathsf{Boole}=\{\mathsf{true}, \mathsf{false\}}$, one can use some suitable copies of $\mathsf{true}$ and $\mathsf{false}$ as the elements of these types.} Moreover, we assume that for any $f \in ([A_1, \ldots, A_n] \to \mathbb{B})^M$, and any $k_1 \in A^M_1, \ldots, k_n\in A^M_n$ there is a singleton $b$-type $\mathcal{T}(f,k_1,\ldots, k_n)=\{ \langle f, k_1, \ldots, k_n \rangle \}$.\footnote{Intuitively, $f$ is a concept (presented as a function) and $k_1, \ldots, k_n$ are its arguments. In $\langle f, k_1, \ldots, k_n \rangle$ we take the concept and the arguments without applying the concept to the arguments. To build some intuitions, we can take an informal example. Consider the sentence ``$7$ is prime''. We can assume that ``$7$'' denotes a particular object, the number $7$, and ``prime'' a particular function $prime$ mapping all prime numbers to $\textsf{true}$ and all other natural numbers to $\textsf{false}$. We can represent the content of the sentence ``$7$ is prime'' as the pair $\langle prime, 7\rangle $. This semantic representation is reminiscent of the theory of \emph{structured propositions} \citep{king24}. 
} 
Moreover, we assume that the $b$-types are closed under the following type-theoretic operations: Cartesian product $\times$, function space formation $\IMPL$, disjoint union $\uplus$, and under the general disjoint unions $\Sigma$ and general products $\Pi$ of families of $b$-types indexed by elements of some $a$-type. That is, for any $a$-type $A^M$ and any family of $b$-types $F = \{ T_k \mid k \in A^M\}$ there is the $b$-type $\Sigma_{k\in A^M}T_k$, consisting of all the pairs $\langle k, r\rangle$, where $k \in A^M$ and $r \in T_k$, and also the $b$-type $\Pi_{k\in A^M}T_k$ consisting of all functions mapping each element $k \in A^M$ to some element of $T_k$. 

By suitable representation of functions, products and disjoint unions, we can ensure that all the $b$-types are disjoint, so that no element is a member of two different $b$-types. In particular, we need to represent disjoint unions in a suitable way, for example as follows: $X \uplus Y = \{ inl_{X, Y} (p) \mid p \in X\} \cup \{ inr_{X, Y} (q) \mid q \in Y\}$, where $inl_{X, Y}(p)$ and $inr_{X, Y} (q)$ are unique objects, distinct from any other objects contained in the $b$-types, from which $p$ and $q$ can be recovered.\footnote{For example, we can take $inl_{X, Y}(p)$ to be the tuple $\langle X, Y, 0, p\rangle$ and $inr_{X, Y} (q)$ to be the tuple $\langle X, Y, 1, q\rangle$.} The subscripts will be usually omitted and we will write simply $inl(p)$ and $inr(q)$. In the rest of the text, it will be assumed that the $b$-types are disjoint, without specifying the representation in detail.

We will be concerned especially with those $b$-types that are expressible by $b$-type symbols. The $b$-type symbols are associated with $b$-types relatively to $M, e$. The $b$-type corresponding to $\varphi$ will be denoted as $\mathcal{R}^M_e(\varphi)$ (we will usually omit the superscript $M$) because there is a tight connection to the notion of resolution from inquisitive logic. The $b$-type $\mathcal{R}_e(\varphi)$  is defined recursively as follows:
\begin{itemize}\setlength{\itemsep}{3pt}
    \item $\mathcal{R}_e(T(s_0,s_1, \ldots, s_n))=\mathcal{T}(|s_0|^M_e, |s_1|^M_e, \ldots, |s_n|^M_e)$;
    \item $\mathcal{R}_e(\varphi \AND \psi) = \mathcal{R}_e(\varphi) \times \mathcal{R}_e(\psi)$;
    \item $\mathcal{R}_e(\varphi \IMPL \psi)=\mathcal{R}_e(\varphi) \to \mathcal{R}_e(\psi)$;
    \item $\mathcal{R}_e(\forall_{x:A} \varphi)=\Pi_{k \in A^M}\mathcal{R}_{e[x\mapsto k]}(\varphi)$;
    \item $\mathcal{R}_e(\varphi \IOR \psi)=\mathcal{R}_e(\varphi) \uplus \mathcal{R}_e(\psi)$;
    \item $\mathcal{R}_e(\IEX_{x:A} \varphi)=\Sigma_{k\in A^M}\mathcal{R}_{e[x\mapsto k]}(\varphi)$.
\end{itemize}
As a  particular case, we have $\mathcal{R}_e(\bot)=\mathcal{R}_e(T(\mathsf{f}))=\mathcal{T}(|\mathsf{f}|^M_e)=\mathcal{T}(\mathsf{false})=\{\mathsf{false}\}$. To take a more complex example, consider the $\mathcal{L}_{inq}$-formula $\forall_{x:\mathbb{D}} \NOT(T(s,x) \AND T(t,x))$, i.e. $\forall_{x:\mathbb{D}} ((T(s,x) \AND T(t,x)) \IMPL \bot)$, where $s, t$ are both constants of the $a$-type $\mathbb{D} \to \mathbb{B}$.  The set $\mathcal{R}_e(\forall_{x:\mathbb{D}} ((T(s,x) \AND T(t,x)) \IMPL \bot))$ contains just one element, namely the function $f$ that maps each element $d \in \mathbb{D}^M$ to the unique function $f_d$ that maps the pair $\langle \langle s^M, d \rangle, \langle t^M, d \rangle \rangle$ to $\mathsf{false}$. As another example, take the formula $\forall_{x:\mathbb{D} \to \mathbb{B}} (T(x, y) \IOR T(x, z))$, where $y, z$ are variables of the type $\mathbb{D}$. The set $\mathcal{R}_e( \forall_{x:\mathbb{D} \to \mathbb{B}} (T(x, y) \IOR T(x, z)))$ contains all functions mapping each function $f \in \mathbb{D}^M \to \mathsf{Boole}$ to either $inl(\langle f, e(y) \rangle)$ or $inr(\langle f, e(z) \rangle)$.

The elements of $\mathcal{R}^M_e(\varphi)$ will be called \emph{possible resolutions of $\varphi$} in $M,e$.\footnote{There is a strong connection to the notion of resolution from propositional inquisitive logic for which the notation $\mathcal{R}(\varphi)$ is commonly used. However, in inquisitive logic, resolutions are typically presented in the object language as declarative formulas. Here we take resolutions as possible meanings of declarative formulas rather than formulas. Each such meaning is model dependent: it is built directly from the entities in the model rather than from expressions in the object language. This shift is important. It will allow us to use resolutions not only in the context of propositional logic but also in the context of (higher-order) predicate inquisitive logic.} The first important observation is that declarative $\mathcal{L}_{inq}$-formulas have only one possible resolution.

\begin{proposition}
If $\alpha$ is a declarative $\mathcal{L}_{inq}$-formula then $\mathcal{R}_e(\alpha)$ is a singleton.
\end{proposition}
\begin{proof}
    Induction on $\alpha$. For example, consider the inductive step for the universal quantifier. Assume that $\mathcal{R}_{e[x\mapsto k]}(\varphi)$ is a singleton, for each $k \in A^M$. Then $\mathcal{R}(\forall_{x:A} \varphi)=\Pi_{k \in A^M}\mathcal{R}_{e[x\mapsto k]}(\varphi)$ contains just one element, namely the function mapping each $k \in A^M$ to the unique element of $\mathcal{R}_{e[x\mapsto k]}(\varphi)$.
\end{proof}

The unique element of $\mathcal{R}^M_e(\alpha)$ will be denoted as $\alpha^*_{M,e}$. If no confusion arises, we write just $\alpha^{*}_e$ or $\alpha^{*}$. The observation that $\mathcal{R}_e(\alpha)$ must be a singleton corresponds to the view that declarative formulas represent declarative propositions and for declarative propositions there is no plurality of answers. Questions are distinguished from declaratives precisely in this respect: they allow for a plurality of answers. For example, if $\mathbb{D}^M$ is infinite then $\mathcal{R}_e(\forall_{x:\mathbb{D}} ?T(s,x))$ is uncountably large: it contains all functions mapping every element $ k\in \mathbb{D}^M$ to one of the two elements of $\mathcal{R}_{e[x\mapsto k]}(?T(s,x))$.\footnote{$\mathcal{R}_{e[x\mapsto k]}(?T(s,x))=\mathcal{R}_{e[x\mapsto k]}(T(s,x) \IOR \NOT T(s,x)) = \mathcal{R}_{e[x\mapsto k]}(T(s,x)) \uplus \mathcal{R}_{e[x\mapsto k]}(\NOT T(s,x))$.}

Resolutions can intuitively be viewed as \emph{objective idealized structured propositions}. They are ``objective'' in the sense that they are built from extralinguistic material (objects in the domain of discourse, truth values, tuples of such entities, functions among such domains, and so on). They are ``idealized'' because not every resolution can be expressed in the language as the cardinality argument shows.\footnote{This is similar to the usual notion of a proposition modeled as an arbitrary set of possible worlds. If there is infinitely many worlds then not every proposition can be expressed in a countable language.} They are ``structured'' in contrast to truth-values or sets of possible worlds. Nevertheless, resolutions can be viewed as ``propositions'' because, as we will see in the next section, they represent idealized processes of determining a truth-value. In an intensional setting which will be introduced in Section \ref{s:infosup} each resolution determines a set of possible worlds.

For a declarative formula $\alpha$, the unique resolution $\alpha^*_{M,e}$ represents the meaning of $\alpha$ in the model $M$ under the assignment $e$. In contrast to a declarative that expresses a single proposition a question expresses a multiplicity of propositions. Thus, a question $\varphi$ is associated with a collection of resolutions rather than a unique one. The type-theoretic operations capture the intended meaning of complex questions: if $\varphi, \psi$ are questions, a resolution of the conjunctive question $\varphi \AND \psi$ is a pair of resolutions respectively resolving $\varphi$ and $\psi$; any resolution of $\varphi \to \psi$ is a specific way of turning resolutions of $\varphi$ into resolutions of $\psi$; a resolution of the general question $\forall_{x:A} \varphi$ is a function mapping each element of $A^M$ to the corresponding resolution of $\varphi$;\footnote{For example, resolutions of the question \emph{which numbers are prime}  are functions mapping each natural number $n$ to a resolution of the question \emph{whether $n$ is prime}.}  every resolution of $\varphi \IOR \psi$ consists of either a resolution of $\varphi$ or a resolution of $\psi$, together with an indication of which disjunct it is a resolution of; a resolution of $\IEX_{x:A} \varphi$ is a pair $\langle k, r \rangle$ where $k$ is an element of $A^M$ and $r$ a corresponding resolution of $\varphi$.\footnote{For example, one resolution of the question \emph{what is an instance of a perfect number} is the pair consisting of the number $6$ and the resolution corresponding to the statement that $6$ is a perfect number.} These conditions are very much reminiscent of the BHK interpretation of intuitionistic connectives.

\section{True resolutions}

Relative to any given model, one can specify the following truth conditions for resolutions:\footnote{The distinction between possible resolutions and true resolutions corresponds to the difference between possible solutions and actual solutions of problems in the original Medvedev's semantics of finite problems.}
\begin{itemize}\setlength{\itemsep}{3pt}
    \item $\langle f, k_1, \ldots, k_n \rangle \in \mathcal{R}_e(T(s_0, s_1, \ldots, s_n))$ is true iff $f(k_1, \ldots, k_n)=\mathsf{true}$;
    \item $\langle r_1, r_2 \rangle \in \mathcal{R}_e(\varphi \AND \psi)$ is true iff $r_1$ is true and $r_2$ is true;
    \item $f \in \mathcal{R}_e(\varphi \IMPL \psi)$ is true iff for all true $r \in \mathcal{R}_e(\varphi)$, $f(r)$ is true;
    \item $f \in \mathcal{R}_e(\forall_{x:A} \varphi)$ is true iff for all $k \in A^M$, $f(k)$ is true;
    \item $inl(r_1) \in \mathcal{R}_e(\varphi \IOR \psi)$ is true iff $r_1$ is true;
    \item $inr(r_2) \in \mathcal{R}_e(\varphi \IOR \psi)$ is true iff $r_2$ is true;
    \item $\langle k, r \rangle \in \mathcal{R}_e(\IEX_{x:A} \varphi)$ is true iff $r$ is true.
\end{itemize}

For example, in every model $\mathcal{R}_e(\bot)=\{\mathsf{false}\}$ and $\mathsf{false}$ is not a true resolution because $\mathsf{false} \neq \mathsf{true}$. For a more complex example, take a model $M$ such that $\mathbb{D}^M$ is the set of natural numbers. Take a variable $x:\mathbb{D}$ and a concept symbol $s:\mathbb{D} \to \mathbb{B}$, such that $s^M$ is the function $prime$ mapping prime numbers to $\mathsf{true}$ and non-prime numbers to $\mathsf{false}$. Let $e$ be an assignment in $M$ such that $e(x)=13$. Consider the formula $?T(s,x)$ representing (relative to $M, e$) the question \emph{whether $13$ is prime}. The question $?T(s,x)$ has two possible resolutions in $M,e$, namely $inl(r_1)$ and $inr(r_2)$, where $r_1=\langle prime, 13 \rangle$ and $r_2$ is the function $f$ mapping $r_1$ to $\mathsf{false}$. While $inl(r_1)$ corresponds to the positive answer to the question, $inr(r_2)$ corresponds to the negative answer. In accordance with the truth conditions for resolutions, $inl(r_1)$ is true because $13$ is prime and $inr(r_2)$ is not true because $r_1$ is true but $f(r_1)$ is not true.

Now consider in the same model the question \emph{which numbers are prime} that can be formalized as $\forall_{x:\mathbb{D}} ?T(s,x)$. Any possible resolution of this question is a function that assigns to every natural number $n$ a possible resolution of the question \emph{whether $n$ is prime}. The positive resolution of the question \emph{whether $n$ is prime} is true if and only if $n$ is prime; and the negative resolution is true if and only if $n$ is not prime. The formula $\forall_{x:\mathbb{D}} ?T(s,x)$ has uncountably many possible resolutions but among them only one true resolution, namely the function assigning to each $n$ the true resolution of the question \emph{whether $n$ is prime}.

The notion of a true resolution can be lifted to declarative $\mathcal{L}_{inq}$-formulas. Let $\alpha$ be declarative. We say that \emph{$\alpha$ is true} in $M,e$ iff $\alpha^*_{M,e}$ is true (in $M$). As a particular important case we obtain that $\bot$ is never true (because $\mathsf{false} \neq \mathsf{true}$). On the declarative fragment, this ``procedural'' semantics is equivalent to the standard model-theoretic semantics of the Church's simple theory of types. Let us illustrate in which sense the two frameworks are equivalent. Take the language $\mathcal{L}^2$ of second-order logic introduced in Section~\ref{s:propasterms}. For every $\mathcal{L}^2$-formula $\vartheta$, which is a particular $a$-term of the type $\mathbb{B}$, there is a corresponding declarative $\mathcal{L}_{inq}$-formula, i.e. a $b$-type symbol, $type(\vartheta)$. We assume that all the $a$-terms corresponding to the logical symbols of the language $\mathcal{L}^2$ are interpreted in $M$ in the usual way (e.g. $\supset$ is interpreted as the usual truth function of material implication). We obtain the following connection between the two semantic frameworks:
\begin{proposition}\label{p:semcorrespondence}
For every $\mathcal{L}^2$-formula $\vartheta$, the following holds:
\[ |\vartheta|^M_e=\mathsf{true} \text{ if and only if } type(\vartheta) \text{ is true in $M,e$}. \]
\end{proposition}
The proposition can be proved by a straightforward induction on $\vartheta$. Instead of formulating the proof, we will just illustrate the proposition with a concrete example of the $\mathcal{L}^2$-formula $\vartheta = \forall^p_1(\lambda X.(X(a) \supset X(b))$, which expresses in the second order language that $a$ and $b$ are identical. We obtain the corresponding $\mathcal{L}_{inq}$-formula $type(\vartheta)=\forall_{x: \mathbb{D} \to \mathbb{B}} (T(x,a) \IMPL T(x,b))$. Note that  (relatively to $M,e$) the unique resolution of $type(\vartheta)$ is the function $g$ that maps each $f \in \mathbb{D}^M \to \mathsf{Boole}$ to the unique function $g_f$ which maps $\langle f, a^M \rangle$ to $\langle f, b^M \rangle$. The following claims are equivalent:
\begin{itemize}\setlength{\itemsep}{3pt}
\item $type(\vartheta)$ is true (in $M,e$);
\item $g$ is true (in $M$);
\item for all $f \in \mathbb{D}^M {\to} \mathsf{Boole}$, $g_f$ is true;
\item for all $f \in \mathbb{D}^M {\to} \mathsf{Boole}$, if $\langle f, a^M \rangle$ is true then $\langle f, b^M \rangle$ is true;
\item for all $f \in \mathbb{D}^M {\to} \mathsf{Boole}$, if $f(a^M) = \mathsf{true}$ then $f(b^M) = \mathsf{true}$;
\item $|\vartheta|^M_e=\mathsf{true}$.
\end{itemize}

\section{Informational support}\label{s:infosup}

Now we will explain how this nonstandard approach to inquisitive semantics relates to the usual one that is based on the support conditions relating information states and formulas. For this purpose, we need to make the setting intensional. 

We can follow the approach that is standard in formal semantics: we include one additional basic $a$-type symbol $\mathbb{W}$. The $a$-type symbol $\mathbb{W}$ represents the type of possible worlds. In any model, $\mathbb{W}$ is interpreted as a nonempty set (of possible worlds). Such enriched models will be called \emph{intensional models}.

In this intensional setting properties and propositions are captured on the level of \emph{intensions} rather than \emph{extensions}. In particular, propositions in a model $M$ are now identified with elements of the type $\mathbb{W} \to \mathbb{B}$. Accordingly, in the intensional version of the language, an $a$-term is a concept symbol if its type has the shape $[A_1, \ldots, A_n] \to (\mathbb{W} \to \mathbb{B})$. Elementary $\mathcal{L}_{inq}$-formulas are formed as before: if $s_0:[A_1, \ldots, A_n] \to (\mathbb{W} \to \mathbb{B})$, $s_1:A_1, \ldots, s_n:A_n$ then $T(s_0,s_1,\ldots,s_n)$ is an elementary $\mathcal{L}_{inq}$-formula. 

We also have to adapt the definition of the constant $\bot$. We employ another logical $a$-constant $id: \mathbb{B} \to (\mathbb{W} \to \mathbb{B})$. In every intensional model it is interpreted by the function that maps any given truth value $k$ and a possible world $w$ to the truth value $k$. So, $id$ is an intensional version of the identity function on truth values. Now we can define $\bot =_{def} T(id, \mathsf{f})$. Semantically, this proposition corresponds to the constant function assigning falsity to every possible world. The remaining formation rules for $\mathcal{L}_{inq}$-formulas are unchanged.

The elements of the $a$-type $(\mathbb{W} \to \mathbb{B})^M$ correspond to characteristic functions of subsets of $\mathbb{W}^M$. In the prose, we will not distinguish between sets and their characteristic functions. The sets of possible worlds can be understood, as is common in inquisitive semantics, as \emph{information states}. If $S$ is such an information state we can now employ the usual talk about the worlds in $S$ (i.e. those $w \in \mathbb{W}^M$ for which $S(w)=\mathsf{true}$). 

The truth conditions for resolutions specified above can now be relativized to single possible worlds of $\mathbb{W}^M$. Instead of saying that $r$ is true in $w$ we also say that $r$ is $w$-true. In an intensional model the elementary $b$-type $\mathcal{T}(f,k_1,\ldots,k_n)$ is defined for $f\in([A_1,\ldots,A_n]\to(\mathbb{W} \to \mathbb{B}))^M$, and remains a singleton containing $\langle f,k_1,\ldots,k_n\rangle$. The relativized truth-conditions look as follows:
\begin{itemize}\setlength{\itemsep}{3pt}
    \item $\langle f, k_1, \ldots, k_n \rangle \in \mathcal{R}_e(T(s_0, s_1, \ldots, s_n))$ is $w$-true iff $f(k_1, \ldots, k_n, w){=}\mathsf{true}$;
    \item $\langle r_1, r_2 \rangle \in \mathcal{R}_e(\varphi \AND \psi)$ is $w$-true iff $r_1$ is $w$-true and $r_2$ is $w$-true;
    \item $f \in \mathcal{R}_e(\varphi \IMPL \psi)$ is $w$-true iff $f(r)$ is $w$-true, for all $w$-true $r \in \mathcal{R}_e(\varphi)$;
    \item $f \in \mathcal{R}_e(\forall_{x:A} \varphi)$ is $w$-true iff  $f(k)$ is $w$-true, for all $k \in A^M$;
    \item $inl(r_1) \in \mathcal{R}_e(\varphi \IOR \psi)$ is $w$-true iff $r_1$ is $w$-true;
    \item $inr(r_2) \in \mathcal{R}_e(\varphi \IOR \psi)$ is $w$-true iff $r_2$ is $w$-true;
    \item $\langle k, r \rangle \in \mathcal{R}_e(\IEX_{x:A} \varphi)$ is true  in $w$ iff $r$ is $w$-true.
\end{itemize}
In the next step one can associate with any resolution $r$ an information state: 
\[ \mathsf{info}(r)=\{w \in \mathbb{W}^M \mid \text{$r$ is $w$-true}\}.\] 
We say that an information state $S$ \emph{supports a resolution} $r$ if $r$ it is true in every world of $S$. We can now define, relative to a given $M, e$, the relation of support between information states and $\mathcal{L}_{inq}$-formulas. For any information state $S \in \mathbb{W}^M \to \mathsf{Boole}$ and any $\mathcal{L}_{inq}$-formula $\varphi$ we say that \emph{$S$ supports $\varphi$ in $M, e$}, and we write $S \Vdash_e \varphi$, if $S$ supports some resolution $r \in \mathcal{R}_e(\varphi)$ (i.e. $S \subseteq \mathsf{info}(r)$). Note that this definition immediately implies three important features of support known from inquisitive semantics.

\begin{proposition}\label{p:aesp-bpp-cup}
The following claims hold in every intensional model $M$ for every $\mathcal{L}_{inq}$-formula $\varphi$:
\begin{itemize}
    \item[(a)] the empty set property: $\emptyset \Vdash_e \varphi$;
    \item[(b)] the persistence property: if $S \Vdash_e \varphi$ and $S' \subseteq S$ then $S' \Vdash_e \varphi$.
\end{itemize}
Moreover, if $\alpha$ is a declarative $\mathcal{L}_{inq}$-formula then its support is closed under arbitrary unions: 
\begin{itemize}
    \item[(c)] the union property: if $S_i \Vdash_e \alpha$, for all $i \in I$, then $\bigcup_{i \in I} S_i \Vdash_e \alpha$.
\end{itemize}
\end{proposition}
\begin{proof}
    (a) and (b) are immediate. (c) follows from the fact that declarative formulas have a unique resolution.
\end{proof}
One can show something stronger, namely that all the standard support conditions for $\Vdash_e$ can be recovered as consequences of the definition of support in terms of resolutions.

\begin{theorem}\label{t:supportrcovered}
The following equivalences hold in any intensional model $M$:
\begin{itemize}\setlength{\itemsep}{3pt}
    \item $S \Vdash_e T(s_0, s_1, \ldots, s_n)$ iff $|s_0|_e(|s_1|_e, \ldots, |s_n|_e,w) = \mathsf{true}$, for every $w$ in $S$;
    \item $S \Vdash_e \NOT \varphi$ iff for all nonempty $S' \subseteq S$, $S' \nVdash \varphi$;
    \item $S \Vdash_e \varphi \AND \psi$ iff $S \Vdash_e \varphi$ and $S \Vdash_e \psi$;
    \item $S \Vdash_e \varphi \IMPL \psi$ iff for all $S' \subseteq S$, if $S' \Vdash_e \varphi$ then $S' \Vdash_e \psi$;
    \item $S \Vdash_e \forall_{x:A} \varphi$ iff for all $k \in A^M$, $S \Vdash_{e[x \mapsto k]} \varphi$;
    \item $S \Vdash_e \varphi \IOR \psi$ iff $S \Vdash_e \varphi$ or $S \Vdash_e \psi$;
    \item $S \Vdash_e \IEX_{x:A} \varphi$ iff for some $k \in A^M$, $S \Vdash_{e[x \mapsto k]} \varphi$.
\end{itemize}
\end{theorem}
\begin{proof}
Induction on the complexity of the $\mathcal{L}_{inq}$-formula. We will show the inductive steps for $\IMPL, \forall$ and $\IEX$. The inductive step for implication consists in the observation that the following claims are equivalent:\footnote{Note that the proof makes substantial use of the axiom of choice in the metalanguage.}
\begin{itemize}\setlength{\itemsep}{3pt}
    \item[1.] $S \Vdash_e \varphi \IMPL \psi$;
    \item[2.] there is $f \in \mathcal{R}_e(\varphi \IMPL\psi)$ such that $S \subseteq \mathsf{info}(f)$;
    \item[3.] there is $f \in \mathcal{R}_e(\varphi) \to \mathcal{R}_e(\psi)$ such that for all $r \in \mathcal{R}_e(\varphi)$, $\mathsf{info}(r) \cap S \subseteq \mathsf{info}(f(r))$;
    \item[4.] for all $S' \subseteq S$, if there is $r \in  \mathcal{R}_e(\varphi)$ such that $S' \subseteq \mathsf{info}(r)$ then there is $r' \in  \mathcal{R}_e(\psi)$ such that $S' \subseteq \mathsf{info}(r')$;
    \item[5.] for all $S' \subseteq S$, if $S' \Vdash_e \varphi$ then $S' \Vdash_e \psi$.
\end{itemize}
The inductive assumption has been used in the equivalence between 4. and 5. For the inductive step for the universal quantifier, observe that the following claims are equivalent: 
\begin{itemize}\setlength{\itemsep}{3pt}
    \item[1.] $S \Vdash_e \forall_{x:A}\varphi$;
    \item[2.] there is $f \in \mathcal{R}_e(\forall_{x:A}\varphi)$ such that $S \subseteq \mathsf{info}(f)$;
    \item[3.] there is $f \in \Pi_{k \in A^M}\mathcal{R}_{e[x\mapsto k]}(\varphi)$ such that for all $k \in A^M$, $S \subseteq \mathsf{info}(f(k))$;
    \item[4.] for all $k \in A^M$ there is $r \in \mathcal{R}_{e[x \mapsto k]}(\varphi)$ such that $S \subseteq \mathsf{info}(r)$;
    \item[5.] for all $k \in A^M$, $S \Vdash_{e[x \mapsto k]} \varphi$.
\end{itemize}
Finally, the inductive step for inquisitive existential quantifier is obtained by the following equivalent claims:
\begin{itemize}\setlength{\itemsep}{3pt}
    \item[1.] $S \Vdash_e \IEX_{x:A}\varphi$;
    \item[2.] there is $r \in \mathcal{R}_e(\IEX_{x:A}\varphi)$ such that $S \subseteq \mathsf{info}(r)$;
    \item[3.] there is $r \in \Sigma_{k \in A^M}\mathcal{R}_{e[x\mapsto k]}(\varphi)$ such that $S \subseteq \mathsf{info}(r)$;
    \item[4.] for some $k \in A^M$ there is $r \in \mathcal{R}_{e[x\mapsto k]}(\varphi)$ such that $S \subseteq \mathsf{info}(r)$;
    \item[5.] for some $k \in A^M$, $S \Vdash_{e[x \mapsto k]} \varphi$.
\end{itemize}
\end{proof}

We will conclude this section by the definition of logical validity for $\mathcal{L}_{inq}$-formulas. First, we say that a resolution $r$ is \emph{necessarily true} in an intensional model $M$ if it is true in every world of $M$, i.e. if $\mathsf{info}(r)=\mathbb{W}^M$. We say that a given $\mathcal{L}_{inq}$-formula $\varphi$ \emph{is resolved in an intensional model $M$ and assignment $e$ in $M$} if and only if there is a resolution $r \in \mathcal{R}_e(\varphi)$ that is necessarily true in the model $M$ (that is, if and only if $S \Vdash_e \varphi$, for every state $S$ in $M$). Finally, we say that $\varphi$ is \emph{logically valid}, and write $\vDash_{inq} \varphi$, if and only if $\varphi$ is resolved in every intensional model $M$ and assignment $e$ in $M$. If $\vDash_{inq} \varphi \IMPL \psi$ and $\vDash_{inq} \psi \IMPL \varphi$ we write $\varphi \equiv_{inq} \psi$ and say that $\varphi, \psi$ are \emph{logically equivalent}.

Proposition \ref{p:semcorrespondence} showed in the extensional setting that there is a correspondence between our notion of truth for resolutions and the standard model-theoretic notion of truth. Since at each world of an intensional model, the interpretation of the declarative fragment reduces to the corresponding extensional semantics, the declarative fragment retains its classical behaviour. That means that our notion of logical validity coincides with classical validity for the declarative fragment of the language $\mathcal{L}_{inq}$. Moreover, Theorem \ref{t:supportrcovered} shows a correspondence with the support-conditional semantics of inquisitive logic. This result implies that the logic generated by the type-theoretic semantics is a conservative extension of the standard first-order inquisitive logic denoted as \textsf{InqBQ} in \cite{ciardelli23}.

In the remainder of the paper, unless stated otherwise, we work with the intensional version of $\mathcal{L}_{inq}$ introduced in this section. 

\section{Normal forms}

In this section, we will show one important application of the setting that we have developed. A key feature of propositional inquisitive logic is the possibility to express every formula in a disjunctive normal form, i.e. as a disjunctive question. Nothing like that is available in the setting of first-order inquisitive logic. We will show that in our more expressive language we again obtain a normal form result comparable to the propositional case. 

We will need a trick that allows us to eliminate inquisitive disjunction from the language and to restrict ourselves to inquisitive existential quantifier. For this purpose we employ the $a$-constant $id: \mathbb{B} \to (\mathbb{W} \to \mathbb{B})$ introduced in the previous section. Recall that it is interpreted as the function that maps any given truth value $k$ and a possible world $w$ to the truth value $k$.

For any assignment $e$ in any intensional model, any state $S$ in that model and any variable $x:\mathbb{B}$, it holds that $S \Vdash_e T(id, x)$ iff $e(x)= \mathsf{true}$, and $S \Vdash_e \NOT T(id, x)$ iff $e(x)= \mathsf{false}$. Now take any declarative $\mathcal{L}_{inq}$-formulas $\alpha, \beta$ and consider the formula:
\[ \alpha \OR_x \beta =_{def} (\alpha \AND T(id, x)) \OR (\beta \AND \NOT T(id, x)). \]
Assume that $x$ does not occur freely in $\alpha$ and $\beta$. Under this assumption, it generally holds: if $e(x) = \mathsf{true}$ then $S \Vdash_e \alpha \OR_x \beta$ iff $S \Vdash_e \alpha$, and if $e(x) = \mathsf{false}$ then $S \Vdash_e \alpha \OR_x \beta$ iff $S \Vdash_e \beta$. It follows that it generally holds that:
\[ S \Vdash_e \alpha \IOR \beta \text{ if and only if }  S \Vdash_e \IEX_{x:\mathbb{B}} (\alpha \OR_x \beta) \]
We can formulate this observation as a logical equivalence: 
\begin{proposition}\label{p:elior}
  $\alpha \IOR \beta \equiv_{inq} \IEX_{x:\mathbb{B}} (\alpha \OR_x \beta)$, for any declarative $\mathcal{L}_{inq}$-formulas $\alpha, \beta$, and any variable $x$ that does not occur freely in $\alpha$ and $\beta$.   
\end{proposition}
\begin{proof} 
First, assume $S \Vdash_e \alpha \IOR \beta$, i.e. $S \Vdash_e \alpha$ or $S \Vdash_e \beta$. If $S \Vdash_e \alpha$ then $S \Vdash_{e[x \mapsto \mathsf{true}]} \alpha \OR_x \beta$. If $S \Vdash_e \beta$ then $S \Vdash_{e[x \mapsto \mathsf{false}]} \alpha \OR_x \beta$. In both cases we obtain $S \Vdash_e \IEX_{x:\mathbb{B}} (\alpha \OR_x \beta)$.

Second, assume $S \Vdash_e \IEX_{x:\mathbb{B}} (\alpha \OR_x \beta)$. Then $S \Vdash_{e[x \mapsto \mathsf{true}]} \alpha \OR_x \beta$ or $S \Vdash_{e[x \mapsto \mathsf{false}]} \alpha \OR_x \beta$. In the first case, $S \Vdash_e \alpha$. In the second case, $S \Vdash_e \beta$. In both cases, $S \Vdash_e \alpha \IOR \beta$.
\end{proof}
Moreover, we will need the following equivalences. The principles (a)-(c) of the following proposition are standard intuitionistically valid principles. The principle (d) is a specific principle of inquisitive logic called \emph{split}. The principle (e) is a version of the axiom of choice.
\begin{proposition}\label{p:dprinciples}
Let $\varphi, \psi$ be $\mathcal{L}_{inq}$-formulas such that the variable $x$ does not occur freely in $\varphi$. Let $\alpha$ be a declarative formula in which $x$ does not occur freely. Then the following equivalences hold: 
\smallskip
\begin{itemize}\setlength{\itemsep}{3pt}
    \item[(a)] $\varphi \AND \IEX_{x:A} \psi \equiv_{inq} \IEX_{x:A}(\varphi \AND  \psi)$;
    \item[(b)] $\varphi \IOR \IEX_{x:A} \psi \equiv_{inq} \IEX_{x:A}(\varphi \IOR  \psi)$;
    \item[(c)] $\IEX_{x:A} \psi \IMPL \varphi \equiv_{inq} \forall_{x:A}(\psi \IMPL  \varphi)$;
    \item[(d)] $\alpha \IMPL \IEX_{x:A} \psi \equiv_{inq} \IEX_{x:A} (\alpha \IMPL \psi)$;
    \item[(e)] $\forall_{x:A}\IEX_{y:B} \psi \equiv_{inq} \IEX_{z:A \to B}\forall_{x:A} \psi[z(x)/y]$.
\end{itemize}
\smallskip
The formula $\psi[z(x)/y]$ in (e) is obtained from $\psi$ by substituting $z(x)$ for every free occurrence of $y$ in $\psi$. Here we assume that $z$ does not occur freely in $\psi$ and $z(x)$ is substitutable for $y$, i.e. $y$ does not occur freely in the scope of any quantifier in $\psi$ that binds $z$ or $x$.
\end{proposition}
\begin{proof}
    We will not go through all the equivalences but we will prove the most interesting cases, namely one direction of (d): $\vDash_{inq} (\alpha \IMPL \IEX_{x:A} \psi) \IMPL \IEX_{x:A} (\alpha \IMPL \psi)$; and one direction of (e):  $\vDash_{inq} \forall_{x:A}\IEX_{y:B} \psi \IMPL \IEX_{z:A \to B}\forall_{x:A} \psi[z(x)/y]$.

    (d) is proved as in first-order inquisitive logic. Assume $S \nVdash_e \IEX_{x:A} (\alpha \IMPL \psi)$. Hence, for every $k \in A^M$, $S \nVdash_{e[x \mapsto k]} \alpha \IMPL \psi$. So, for every $k \in A^M$ there is $S_k \subseteq S$ such that $S_k \Vdash_{e[x \mapsto k]} \alpha$ but $S_k \nVdash_{e[x \mapsto k]} \psi$. Since $x$ does not occur freely in $\alpha$ we also obtain  $S_k \Vdash_{e} \alpha$. Let $S'=\bigcup_{k \in A^M} S_k$. We obtain that $S' \subseteq S$. By the union property for declarative $\mathcal{L}_{inq}$-formulas (Proposition \ref{p:aesp-bpp-cup}-c), we obtain $S' \Vdash_e \alpha$. By the persistence property (Proposition \ref{p:aesp-bpp-cup}-b), we obtain that for every $k \in A^M$, $S' \nVdash_{e[x \mapsto k]} \psi$. Hence, $S' \nVdash_{e} \IEX_{x:A} \psi$. We have shown that $S \nVdash_e \alpha \IMPL \IEX_{x:A} \psi$.

    (e) is proved by a straightforward translation of the formula into the metalanguage. Assume $S \Vdash_e \forall_{x:A}\IEX_{y:B} \psi$. Then for all $k \in A^M$ there is $l \in B^M$ such that $S \Vdash_{e[x \mapsto k][y \mapsto l]} \psi$. Hence, there is a function $f: A^M \to B^M$ such that for all $k \in A^M$, $S \Vdash_{e[x \mapsto k][y \mapsto f(k)]} \psi$. Since $z(x)$ is substitutable for $y$ in $\psi$, it follows that there is a function $f: A^M \to B^M$ such that for all $k \in A^M$, $S \Vdash_{e[z\mapsto f][x \mapsto k]} \psi[z(x)/y]$. Hence, $S \Vdash_e \IEX_{z:A \to B}\forall_{x:A} \psi[z(x)/y]$.
\end{proof}
The equivalences expressed in Propositions \ref{p:elior} and \ref{p:dprinciples}, together with other basic principles like replacement of equivalent formulas and renaming of bound variables, allow us to systematically eliminate all occurrences of inquisitive disjunction and pull all inquisitive existential quantifiers to the surface of the formula (with possible switches to universal quantifiers).

\begin{theorem}
For any $\mathcal{L}_{inq}$-formula $\varphi$ there are variables $x_1:A_1, \ldots, x_n:A_n$ and a declarative $\mathcal{L}_{inq}$-formula $\alpha$ such that:
\[\varphi \equiv_{inq} \IEX_{x_1:A_1} \ldots \IEX_{x_n:A_n} \alpha. \]
\end{theorem}
\begin{proof}
One can first prove the claim by induction for any $\IOR$-free formula $\varphi$. Assume that $\psi \equiv_{inq} \IEX_{x_1:A_1} \ldots \IEX_{x_n:A_n} \alpha$ and $\chi \equiv_{inq} \IEX_{y_1:B_1} \ldots \IEX_{y_m:B_m} \beta$, as the inductive assumptions. We can further assume that none of the variables $x_1, \ldots, x_n$ occurs in $\beta$ and none of the variables $y_1, \ldots, y_m$ occurs in $\alpha$ (we can always rename the bound variables in a suitable way). The inductive step for $\AND$ is obtained by repeated application of Proposition \ref{p:dprinciples}-a. The inductive step for $\IMPL$ consists in observing that the following formulas are equivalent, using the inductive assumption and Proposition \ref{p:dprinciples}-c,d:
\begin{itemize}\setlength{\itemsep}{3pt}
\item $\psi \IMPL \chi$
\item $\IEX_{x_1:A_1} \ldots \IEX_{x_n:A_n} \alpha \IMPL \IEX_{y_1:B_1} \ldots \IEX_{y_m:B_m} \beta$
\item $\forall_{x_1:A_1} \ldots \forall_{x_n:A_n}(\alpha \IMPL \IEX_{y_1:B_1} \ldots \IEX_{y_m:B_m} \beta)$
\item $\forall_{x_1:A_1} \ldots \forall_{x_n:A_n}\IEX_{y_1:B_1} \ldots \IEX_{y_m:B_m}(\alpha \IMPL  \beta)$
\end{itemize}
In the last formula one can pull the existential quantifiers by repeated use of the axiom of choice (Proposition \ref{p:dprinciples}-e). Similarly, in the inductive step for $\forall$ we obtain the equivalence between $\forall_{x:A} \chi$ and $\forall_{x:A} \IEX_{y_1:B_1} \ldots \IEX_{y_m:B_m} \beta$ by the inductive assumption, and then we repeatedly apply to the latter the axiom of choice (Proposition~\ref{p:dprinciples}-e). Finally, we observe that the inductive step for $\IEX$ is immediate. 

 Now we can consider arbitrary $\varphi$, with possible occurrences of $\IOR$. In the process of eliminating $\IOR$ from $\varphi$, we proceed in the following steps: First, we find an occurrence of $\psi\IOR\chi$ inside $\varphi$ such that $\psi, \chi$ are $\IOR$-free. We transform $\psi$ into a normal form $\IEX_{x_1:A_1} \ldots \IEX_{x_n:A_n} \alpha$ and $\chi$ into a normal form $\IEX_{y_1:B_1} \ldots \IEX_{y_m:B_m} \beta$. Then we eliminate the occurrence of $\IOR$ as follows, applying Propositions \ref{p:elior} and \ref{p:dprinciples}-b:
\begin{itemize}\setlength{\itemsep}{3pt}
\item $\psi\IOR\chi$
\item $\IEX_{x_1:A_1} \ldots \IEX_{x_n:A_n} \alpha \IOR \IEX_{y_1:B_1} \ldots \IEX_{y_m:B_m} \beta$
\item $\IEX_{x_1:A_1} \ldots \IEX_{x_n:A_n}\IEX_{y_1:B_1} \ldots \IEX_{y_m:B_m}(\alpha \IOR \beta)$
\item $\IEX_{x_1:A_1} \ldots \IEX_{x_n:A_n}\IEX_{y_1:B_1} \ldots \IEX_{y_m:B_m}\IEX_{z:\mathbb{B}} (\alpha \OR_z \beta)$
\end{itemize}
Then we can find a new occurrence of $\IOR$ in $\varphi$ with the property that it has no other inquisitive disjunction in its scope. We eliminate the new occurrence in the same way and repeat the process until all occurrences of inquisitive disjunction are eliminated.
\end{proof}
We illustrate the transformation to the normal form on the formula $\forall_{x: \mathbb{D}} ?T(t,x)$, where $t,x$ are $a$-terms respectively of types $\mathbb{D} \to (\mathbb{W} \to \mathbb{B})$ and $\mathbb{D}$. The following formulas are equivalent:
\begin{itemize}\setlength{\itemsep}{3pt}
    \item $\forall_{x: \mathbb{D}} ?T(t,x)$, i.e. $\forall_{x: \mathbb{D}} (T(t,x)\IOR \NOT T(t,x))$
    \item $\forall_{x: \mathbb{D}} \IEX_{y:\mathbb{B}}(T(t,x)\OR_y \NOT T(t,x))$
    \item $\IEX_{z:\mathbb{D} \to \mathbb{B}} \forall_{x: \mathbb{D}} (T(t,x)\OR_{z(x)} \NOT T(t,x))$
\end{itemize}
We can also consider the formula $\forall_{x:\mathbb{D}}\IEX_{y:\mathbb{D}}T(t,x,y) \IMPL \forall_{x:\mathbb{D}}\IEX_{y:\mathbb{D}}T(s,x,y)$. The following formulas are equivalent:
\begin{itemize}\setlength{\itemsep}{3pt}
    \item $\forall_{x:\mathbb{D}}\IEX_{y:\mathbb{D}}T(t,x,y) \IMPL \forall_{x:\mathbb{D}}\IEX_{y:\mathbb{D}}T(s,x,y)$
    \item $\IEX_{z:\mathbb{D} \to\mathbb{D}}\forall_{x:\mathbb{D}}T(t,x,z(x)) \IMPL \forall_{u:\mathbb{D}}\IEX_{y:\mathbb{D}}T(s,u,y)$  
    \item $\forall_{z:\mathbb{D} \to\mathbb{D}}(\forall_{x:\mathbb{D}}T(t,x,z(x)) \IMPL \forall_{u:\mathbb{D}}\IEX_{y:\mathbb{D}}T(s,u,y))$
    \item $\forall_{z:\mathbb{D} \to\mathbb{D}}\forall_{u:\mathbb{D}}\IEX_{y:\mathbb{D}}(\forall_{x:\mathbb{D}}T(t,x,z(x)) \IMPL T(s,u,y))$
    \item $\forall_{z:\mathbb{D} \to\mathbb{D}}\IEX_{v:\mathbb{D}\to \mathbb{D}}\forall_{u:\mathbb{D}}(\forall_{x:\mathbb{D}}T(t,x,z(x)) \IMPL T(s,u,v(u)))$
    \item $\IEX_{w:(\mathbb{D}\to \mathbb{D})\to (\mathbb{D}\to \mathbb{D}) }\forall_{z:\mathbb{D} \to\mathbb{D}}\forall_{u:\mathbb{D}}(\forall_{x:\mathbb{D}}T(t,x,z(x)) \IMPL T(s,u,(w(z))(u)))$
\end{itemize}

\section{Proof $b$-terms and resolutions}

We first introduced $a$-type symbols and $a$-terms. Then we introduced $b$-type symbols, i.e. $\mathcal{L}^{inq}$-formulas. But we have not yet said anything about $b$-terms. They can be introduced in the form of a deductive calculus as proof terms. This would lead to a type-theoretic deductive system for inquisitive logic. We cannot hope to effectively construct a system that is sound and complete with respect to the semantics. Our notion of logical validity conservatively extends both the validity of second-order classical logic and the validity of first-order inquisitive logic, neither of which is recursively enumerable \citep{ciardellikontinen26}. But one can start building a system of rules capturing the most essential features of the logic. In particular, one can hope to construct a system of rules in which it is possible to reconstruct purely syntactically the normal form theorem. Such a system should be based on formation, introduction, elimination and computation rules, in the style of Martin-Löf's constructive type theory, and it should be guided by some form of the Curry-Howard correspondence. A fragment of such a possible calculus designed for propositional intuitionistic inquisitive logic has been studied in \cite{pezlar25} and \cite{pezlarpuncochar}.

The expected system will be complex and its development will require a separate paper. We therefore leave a systematic construction of the system to future work. Nevertheless, we will now address some conceptual issues and make some preliminary observations concerning the nature of such a system. 

 Let us discuss possible interpretation of its rules with respect to the semantics. Take a derivation in a standard system of natural deduction, for example a derivation of any formula of the shape $(\varphi \AND \psi) \IMPL \chi$ from the formula $\varphi \IMPL \chi$. The derivation can look like this:
\smallskip
\begin{center}
        \AxiomC{$\varphi \IMPL \chi$}  
        \AxiomC{$[\varphi \AND \psi]^1$}
        \UnaryInfC{$\varphi$}
        \BinaryInfC{$\chi$}
        \RightLabel{\scriptsize($1$)}       
        \UnaryInfC{$(\varphi \AND \psi) \IMPL \chi$}
\DisplayProof
\end{center}
\smallskip
One can keep track of the structure of the derivation by decorating the formulas in the derivation with lambda proof terms:

\begin{center}
        \AxiomC{$u: \varphi \IMPL \chi$}  
        \AxiomC{$v: \varphi \AND \psi$}
        \UnaryInfC{$fst(v): \varphi$}
        \BinaryInfC{$ap(u,fst(v)): \chi$}
        \UnaryInfC{$\lambda v.ap(u,fst(v)): (\varphi \AND \psi) \IMPL \chi$}
\DisplayProof
\end{center}

In accordance with the Curry-Howard isomorphism, the structure of the final lambda term encodes the structure of the whole derivation. Note that if proof terms are present, we do not have to mark explicitly which assumptions have been discharged. This information can be read off directly from the proof term: its free variables indicate which assumptions remain undischarged. In particular, the proof term $\lambda v.ap(u,fst(v)): (\varphi \AND \psi) \IMPL \chi$, formulated in the context where the variables $u: \varphi \IMPL \chi$, $v: \varphi \AND \psi$ were declared, has only one free variable, the variable $u$ of the type $\varphi \IMPL \chi$. That is why the derivation is a derivation of $(\varphi \AND \psi) \IMPL \chi$ from the open assumption $\varphi \IMPL \chi$.

Such proof terms, like $\lambda v.ap(u,fst(v))$, can play the role of $b$-terms and constructions of $b$-terms thus coincide with derivations in a system of natural deduction. The particular $b$-term $\lambda v.ap(u,fst(v))$ is a $b$-term of the type $(\varphi \AND \psi) \IMPL \chi$. Each $b$-term $p : \varphi$ can be viewed as a name for resolutions. More precisely, once assignments to $b$-variables are specified, each $b$-term $p:\varphi$ can be interpreted as a possible resolution of $\varphi$.

To define the interpretation of $b$-terms, we need to distinguish assignments to $a$-variables from assignments to $b$-variables. Let $M$ be a model and let $e$ be an assignment to the $a$-variables, as defined above. Since the $b$-type $\mathcal{R}^M_e(\varphi)$ associated with a $\mathcal{L}_{inq}$-formula $\varphi$ depends on $M$ and $e$, assignments to $b$-variables must be defined relative to $M,e$. A $b$-assignment over $M,e$ is a map $\eta$ which assigns to every $b$-variable $u:\varphi$ an element $\eta(u)\in \mathcal{R}^M_e(\varphi)$. Thus, the interpretation of a $b$-term depends on both an $a$-assignment $e$ and a $b$-assignment $\eta$ over $M,e$. We will write $|p|^M_{e,\eta}\in \mathcal{R}^M_e(\varphi)$ for the resolution denoted by a $b$-term $p:\varphi$. When $M$, $e$, or $\eta$ are clear from the context, the corresponding indices will be omitted.

Given the notion of $b$-assignment, the definition of the interpretation map associating each $b$-term $p: \varphi$ with a corresponding resolution $|p|_{e,\eta} \in \mathcal{R}^M_e(\varphi)$ is straightforward. For example, consider the terms of the forms $\lambda u.p$ and $ap(p, q)$ introduced by the standard introduction and elimination rules for implication:
\smallskip
\begin{center}
\begin{tabular}{ccc}

        \AxiomC{$[u: \varphi]$}
        \noLine
        \UnaryInfC{$p: \psi$}
              \UnaryInfC{$\lambda u.p: \varphi \IMPL \psi$}
\DisplayProof

& \phantom{X} &

            \AxiomC{$p: \varphi \IMPL \psi$}
              \AxiomC{$q: \varphi$}
              \BinaryInfC{$ap(p, q): \psi$}
\DisplayProof 

\end{tabular}
\end{center}
\smallskip
We can assign to these terms resolutions in any given model $M$ in accordance with the following recursive clauses:
\begin{itemize}\setlength{\itemsep}{3pt}
    \item if $u:\varphi$ and $p:\psi$ then $|\lambda u.p|_{e,\eta}(r) = |p|_{e,\eta[u\mapsto r]}$, for every $r \in \mathcal{R}_e(\varphi)$;
    \item if $p:\varphi \IMPL \psi$ and $q:\varphi$ then $|ap(p,q)|_{e,\eta} = |p|_{e,\eta}(|q|_{e,\eta})$.
\end{itemize}
Hence, as desired, we have guaranteed that (a) if $|u|_{e,\eta} \in \mathcal{R}_e(\varphi)$ and $|p|_{e,\eta} \in \mathcal{R}_e(\psi)$ then $|\lambda u.p|_{e,\eta} \in \mathcal{R}_e(\varphi \IMPL \psi)$; (b) if $|p|_{e,\eta} \in \mathcal{R}_e(\varphi \IMPL \psi)$ and $|q|_{e,\eta}\in\mathcal{R}_e(\varphi)$ then $|ap(p,q)|_{e,\eta} \in \mathcal{R}_e(\psi)$.

Moreover, the interpretation of terms interacts with the truth-conditions for resolutions in a desired way. In particular, the rules are \emph{truth preserving} in the following sense. Consider first the elimination rule. Relative to any given possible world of any intensional model, it holds that if $|p|_{e,\eta}$ is a true resolution of $\varphi \IMPL \psi$ (i.e. a truth-preserving function from the resolutions of $\varphi$ to the resolutions of $\psi$) and $|q|_{e,\eta}$ is a true resolution of $\varphi$ then $|ap(p,q)|_{e,\eta}$ is a true resolution of $\psi$. As regards the introduction rule, we obtain the following: Assume that for every $e,\eta$, if $|u|_{e,\eta}$ is a true resolution of $\varphi$ then $|p|_{e,\eta}$ (where the variable $u$ may occur free in $p$) is a true resolution of $\psi$. Then for every $e, \eta$, $|\lambda u.p|_{e,\eta}$ is a true resolution of $\varphi \IMPL \psi$.

This truth-preserving feature of the rule is a mark of soundness for the potential system that we might want to build. The statement of soundness then has the following shape: \emph{If $p$ is a closed term of the type $\varphi$ then $p$ denotes in every intensional model a necessarily true resolution and thus the formula $\varphi$ must be logically valid.}

It is important to distinguish the proof-theoretic notion of having a closed term from the semantic notion of logical validity defined above. Semantic validity requires that in every model there exists a necessarily true resolution of the formula; the existence of a closed proof term is a stronger requirement, since a single term provides a uniform method for obtaining such a resolution in every model. Thus, soundness guarantees that every formula for which there is a closed proof term is semantically valid, but the converse cannot in general be expected.

To illustrate the meaning of the required soundness theorem, take again the $b$-term $\lambda v.ap(u,fst(v))$. To be able to associate the term with a resolution in a given model $M$ we need to add the clauses stating how to evaluate variables and the terms of the form $fst(p)$. These clauses are straightforward: 
\begin{itemize}\setlength{\itemsep}{3pt}
\item for every variable $u:\varphi$ we have $|u|_{e,\eta}=\eta(u)$;
\item if $p:\varphi \AND \psi$ and $|p|_{e,\eta}=\langle r_1, r_2 \rangle$ then $|fst(p)|_{e,\eta}=r_1$.
\end{itemize}
 The $b$-term $\lambda v.ap(u,fst(v))$ is not closed and in a particular model it can denote a false resolution of its type $(\varphi \AND \psi) \IMPL \chi$. But the term can be closed by binding the open variable $u$:
\[\lambda u\lambda v.ap(u,fst(v)): (\varphi \IMPL \chi) \to ((\varphi \AND \psi) \IMPL \chi)\]
The resulting $b$-term represents a general template for or method of constructing in any (intensional) model a (necessarily) true resolution of the $b$-type $(\varphi \IMPL \chi) \to ((\varphi \AND \psi) \IMPL \chi)$. Such resolution is a function that always turns true resolutions of  $\varphi \IMPL \chi$ into true resolutions of $(\varphi \AND \psi) \IMPL \chi$. The existence of such a general method of constructing necessarily true resolutions is a guarantee of logical validity of the corresponding $b$-type.

\section{Conclusion}

In this paper, we have taken some first steps towards the development of a type-theoretic inquisitive logic. Our focus has been primarily semantic. In particular, we have developed a type-theoretic semantics for higher-order inquisitive logic. The framework is motivated by Medvedev’s semantics of finite problems, which was originally formulated for a propositional language and therefore had to be adapted to the higher-order inquisitive setting. Further adjustments were required to ensure that declarative formulas retain their classical behaviour.

We have shown how the usual support-conditional semantics of inquisitive logic can be recovered within this setting. We have also proved a semantic normal form theorem analogous to the corresponding theorem of propositional inquisitive logic. An important point is that the analogous result is lost in first-order inquisitive logic. Its recovery in the more expressive higher-order type-theoretic setting is therefore a desirable feature of the present framework.

We have also stressed that the framework brings to light a parallel between two semantic and two type-theoretic traditions. The difference between ordinary Tarskian truth-conditional semantics and the support-conditional semantics employed in inquisitive logic parallels the difference between Church’s tradition of simple type theory, in which logical formulas are represented as terms, and Martin-L\"{o}f’s  constructive tradition, in which logical formulas are identified with types.

The present paper should be regarded as a starting point for the broader project of developing a fully fledged framework of type-theoretic inquisitive logic. It opens several directions for future research. The first major task is to develop a sound deductive system that captures the essential features of the logic and allows the normal form theorem to be obtained syntactically. Such a framework can be envisaged as a version of Martin-L\"{o}f’s constructive type theory based on formation, introduction, elimination, and computation rules, but one in which propositions behave classically while other types, representing problems or questions, are grounded in propositional content through the normal form result. Such a system would provide a way of reconciling constructive and classical logic along the lines proposed by Kolmogorov.

In this paper, we have made only some preliminary observations concerning such a calculus, leaving its full development for future work. Among the main tasks will be to investigate identity in the system, formulate computation rules, derive the axiom of choice and the split principle, and incorporate rules for Boolean values that allow inquisitive disjunction to be reduced to the inquisitive existential quantifier, which will make possible to transform arbitrary types into normal form within the system. We will also need to address normalization and establish the existence and disjunction properties in order to demonstrate syntactically the constructive character of the inquisitive operators.

Even this preliminary discussion, however, already raises some interesting philosophical issues. The idea that closed terms represent uniform methods for resolving problems or questions closely follows Kolmogorov’s criterion for the logical validity of problems. According to this criterion, a form of problems is logically valid when there is a general method for resolving every concrete problem of that form. In the framework envisaged here, a closed proof term exhibits such a uniform method and therefore guarantees the semantic validity of the problem or question form represented by its type. The converse need not hold: semantic validity requires the existence of a suitable resolution in every model, but not that these resolutions be generated uniformly by a single proof term.

The resulting framework provides a somewhat unusual interpretation of constructive logic, but one that accords with Kolmogorov’s proposal for reconciling classical and constructive reasoning. Constructive reasoning is often associated with the view that mathematical existence does not transcend available methods of construction: the existence of an object is understood in terms of the possibility of constructing it. On this understanding, ontic notions are explained in terms of epistemic ones.

Our framework presents a different picture. Its semantics preserves a classical notion of existence. For example, quantification over all functions from natural numbers to natural numbers is not restricted to computable functions. We therefore retain a distinction between what there is and what can be constructed. Yet the logic remains constructive: its constructive character concerns the interpretation of formulas as questions expressing problems and the methods available for resolving them.

To illustrate this contrast, consider the type $\bot$. In the usual propositions-as-types interpretation, falsity is represented by the empty type. In our semantics, by contrast, this type always has exactly one resolution, corresponding to falsity. Nevertheless, any sound deductive system of the envisaged kind cannot admit a closed term of this type, and hence the corresponding formula must remain unprovable. In other words, the semantics allows resolutions that exist but cannot be constructed within the system. The existence of a semantic resolution is therefore distinguished from its representability or constructibility by a closed term. In this way, the framework preserves a distinction between the ontic and the epistemic realms and, at the same time, provides a constructive account of problem solving.

\end{document}